\documentclass[11pt]{article}
\usepackage{amsmath,amsfonts,amsthm,amssymb}
\usepackage{hyperref,setspace,geometry,color}
\usepackage{abstract}
\usepackage{stackengine,scalerel}
\usepackage[nopatch=footnote]{microtype}
\hypersetup{hidelinks,
 pdftitle={An answer to Thompson’s question on nilpotent injectors and conjugacy classes},
 pdfauthor={Quanfu Yan},
 pdfsubject={An answer to Thompson’s question on nilpotent injectors and conjugacy classes},
 pdfkeywords={nilpotent injector, conjugacy class, pi-block, Fitting subgroup}}
\title{\textbf{An answer to Thompson’s question on nilpotent injectors and conjugacy classes}}
\author{Quanfu Yan\\[0.6em]
\small School of Mathematical Sciences, Peking University,
Beijing 100871, China.\\
\small\textit{Email addresses:}
\href{mailto:751367135@qq.com}{\texttt{751367135@qq.com}},
\href{mailto:qyan5@kent.edu}{\texttt{qyan5@kent.edu}}}
\date{}
\newtheorem{theorem}{Theorem}[section]
\newtheorem{proposition}[theorem]{Proposition}
\newtheorem{lemma}[theorem]{Lemma}
\newtheorem{corollary}[theorem]{Corollary}
\theoremstyle{definition}

\newtheorem{remark}[theorem]{Remark}
\newtheorem{example}[theorem]{Example}
\allowdisplaybreaks

\expandafter\let\expandafter\oldproof\csname\string\proof\endcsname
\let\oldendproof\endproof
\renewenvironment{proof}[1][\proofname]{%
 \oldproof[\normalfont\bfseries #1]%
}{\oldendproof}

\stackMath
\def\trianglelefteqslant{\ThisStyle{\mathrel{%
 \stackinset{r}{.75pt+.15\LMpt}{t}{.1\LMpt}{\rule{.3pt}{1.1\LMex+.2ex}}{\SavedStyle\leqslant}%
}}}
\renewcommand{\unlhd}{\trianglelefteqslant}
\renewcommand{\le}{\leqslant}
\renewcommand{\ge}{\geqslant}

\newcommand{\normal}{\unlhd}
\DeclareMathOperator{\Irr}{Irr}
\DeclareMathOperator{\Syl}{Syl}
\DeclareMathOperator{\Hall}{Hall}
\DeclareMathOperator{\Aut}{Aut}
\newcommand{\F}{\mathrm F}

\begin{document}
\maketitle

\begin{abstract}
Let $I$ be a nilpotent injector of a finite solvable group $G$. We prove that every subgroup of $G$ has at most $|I|$ conjugacy classes, answering a question of Thompson.
More generally, let $F$ be the Fitting subgroup of $G$ and let $\sigma$ be the set of primes dividing $|F|$. The same bound holds if $C_G(F)\le F$ and $G$ is $p$-solvable for every $p\in\sigma$.
We give examples in which a subgroup has exactly $|I|$ conjugacy classes and the earlier upper bound $|G|_\sigma$ exceeds $|I|$ by an arbitrarily large factor.
We give two applications. First, if $B$ is a $\pi$-block of a $\pi$-separable group with solvable defect group $D$, then the number of irreducible characters in $B$ is at most the order of a nilpotent injector of $D$.
For every $m\ge1$, we construct a block with defect group $D\cong A_4^m$ for which equality holds. It has exactly $4^m$ irreducible characters, while $|D|=12^m$.
Second, under the same hypotheses on $G$, if $A\le\Aut(G)$ has order coprime to $|G|$, then every subgroup of $G\rtimes A$ has at most $|I|$ conjugacy classes.
\end{abstract}

\noindent\textit{MSC:} 20D10; 20E45

\noindent\textit{Keywords:} Nilpotent injector; conjugacy class;
$\pi$-block; Fitting subgroup.

\section{Introduction}

For a finite group $G$, let $k(G)$ denote its number of conjugacy classes, or equivalently its number of irreducible complex characters. A subgroup $I$ of $G$ is a \emph{nilpotent injector} if $I\cap S$ is a maximal nilpotent subgroup of $S$ for every subnormal subgroup $S$ of $G$. In a private communication to Robinson, Thompson asked whether $k(G)\le |I|$ for every finite solvable group $G$ and every nilpotent injector $I$ of $G$; see \cite[p.~350]{Robinson}. Robinson observed that the $k(GV)$ problem implies this inequality when $\F(G)$ is a $p$-group \cite[p.~349]{Robinson}. The coprime $k(GV)$ theorem was subsequently proved in \cite{GMRS}.

Recall that $G$ is $\mathcal N$-constrained if $C_G(\F(G))\le\F(G)$. Mann proved that nilpotent injectors exist
and are conjugate in these groups \cite{Mann}; see also \cite[Introduction and Section~2]{ALS}. We denote their common order by $\iota(G)$. Every solvable group is $\mathcal N$-constrained. Robinson also asked whether the bound holds for every $\mathcal N$-constrained group \cite[p.~959]{RobinsonOW}.

We prove Thompson's inequality for every finite solvable group. In fact, the same bound holds for
\[
 \kappa(G)=\max_{U\le G}k(U).
\]
We prove the following result under a local solvability assumption.

\begin{theorem}\label{thm:main}
Let $G$ be a finite $\mathcal N$-constrained group. Suppose that $G$ is $p$-solvable for every prime $p$ dividing $|\F(G)|$. Then $\kappa(G)\le\iota(G).$ In particular, if $G$ is solvable and $I$ is a nilpotent injector of $G$, then $k(U)\le |I|$ for every $U\le G$.
\end{theorem}

For solvable $G$, let $\pi=\pi(\F(G))$. Cossey, Halasi, Mar\'oti, and Nguyen
\cite[Theorem~7]{CHMN} obtained the bound $k(G)\le |G|_\pi$.
The bound $\kappa(G)\le |G|_\pi$ for solvable $G$ occurs in \cite[proof of Theorem~13]{GR}.
Sambale proved it for every $\pi$-separable group with $O_{\pi'}(G)=1$ \cite[Theorem~8]{SambaleKB}.
Under the hypotheses of Theorem~\ref{thm:main}, these conditions hold for $\pi=\pi(\F(G))$.
The ratio of the earlier bound $|G|_\pi$ to $\iota(G)$ can be arbitrarily large (Example~\ref{ex:strict-injector-bound}).

When $G$ has a self-centralizing abelian normal subgroup, the bound takes the following explicit form. For a finite abelian group $A$ and a prime $p$, let $A_{p'}$ denote its unique Hall $p'$-subgroup.

\begin{theorem}\label{thm:abelian-normal}
Let $A$ be an abelian normal subgroup of a finite group $G$, and suppose that $C_G(A)=A$. If $G$ is $p$-solvable for every prime $p$ dividing $|A|$, then
\[
 \kappa(G)\le\prod_{p\mid |A|}|C_G(A_{p'})|_p.
\]
\end{theorem}

For $\pi=\pi(A)$, this bound agrees with Sambale's bound $|G|_\pi$ when $|\pi|=1$ and can be smaller when $|\pi|>1$. Proposition~\ref{prop:abelian-injectors} identifies the product in Theorem~\ref{thm:abelian-normal} with $\iota(G)$ for every such $A$. Applied to semidirect products, Theorem~\ref{thm:abelian-normal} also gives a bound for faithful non-coprime actions on abelian groups under local solvability assumptions. For related work on the non-coprime $k(GV)$ problem, see~\cite{KellerNonCoprime} and \cite[Chapter~13]{SchmidKGV}.

Our first application, in Section~\ref{sec:piblocks}, concerns $\pi$-blocks. Slattery developed their theory for $\pi$-separable groups in \cite{SlatteryI,SlatteryII}. A $\pi$-block is a minimal nonempty subset of $\Irr(G)$ which is a union of $p$-blocks for every $p\in\pi$. We write $k(B)=|B|$. Sambale proved that $k(B)\le |D|$ for every $\pi$-block of a $\pi$-separable group with defect group $D$ \cite[Theorem~3]{SambaleKB}. For solvable defect groups, we obtain the following bound.

\begin{theorem}\label{thm:piblock}
Let $G$ be a finite $\pi$-separable group, and let $B$ be a $\pi$-block of $G$ with solvable defect group $D$. Then $k(B)\le\iota(D).$
\end{theorem}

The group $G$ need not be solvable. For nonnilpotent $D$, the new bound replaces $|D|$ by the smaller quantity $\iota(D)$; the strict inequality $k(B)<|D|$ for nonabelian $D$ was already known \cite[Theorem~7]{SambaleKB}. We construct blocks with $D\cong A_4^m$ and $k(B)=\iota(D)=4^m$, whereas $|D|=12^m$ (Example~\ref{ex:app-nonsolvable-block}). Example~\ref{ex:app-not-class-number-defect} shows that $\iota(D)$ cannot be replaced by $k(D)$.

Our second application concerns coprime automorphisms. For $A\le\Aut(G)$ with $(|G|,|A|)=1$,
Sambale's Theorem~8 \cite{SambaleKB} gives $\kappa(G\rtimes A)\le |G|$.
Under the hypotheses of Theorem~\ref{thm:main}, Corollary~\ref{cor:coprime-injector} gives the sharper bound $\kappa(G\rtimes A)\le\iota(G)$.
In Example~\ref{ex:coprime-sharp}, equality holds with $A=A_5$, while even the smallest upper bound given by Sambale's theorem exceeds $\iota(G)$ by an arbitrarily large factor.

\medskip
\noindent\textit{Notation.}
All groups in this paper are finite. We write $\pi(G)$ for the set of prime divisors of $|G|$, and $n_\pi$ for the largest $\pi$-number dividing a positive integer $n$; in particular, $n_p$ is its $p$-part. For a finite nilpotent group $V$, we write $V_p$ and $V_{p'}$ for its unique Sylow $p$-subgroup and Hall $p'$-subgroup, respectively. The Fitting and Frattini subgroups are denoted by $\F(G)$ and $\Phi(G)$. A group is $\pi$-separable if it has a normal series whose factors are $\pi$-groups or $\pi'$-groups. We use $\pi$-solvable to mean $p$-solvable for every $p\in\pi$. For an action of $H$ on $V$, its kernel is denoted by $C_H(V)$. For $\lambda\in\Irr(V)$, let $H_\lambda$ denote its stabilizer
in $H$.

\section{Preliminary lemmas}\label{sec:prelim}

We begin with three elementary lemmas on class numbers. The first is a special case of \cite[Lemma~2]{Nagao}; we include a short proof for completeness.

\begin{lemma}\label{lem:coset}
Let $T$ be a subgroup of a finite group $G$, and let $x\in N_G(T)$. Then the number of $T$-conjugacy orbits in $Tx$ is the number of conjugacy classes of $T$ fixed by $x$, and is at most $k(T)$.
\end{lemma}

\begin{proof}
By the orbit-counting formula, the number of $T$-orbits in $Tx$ is
\[
 \frac1{|T|}\sum_{t\in T}|C_{Tx}(t)|.
\]
The set $C_{Tx}(t)$ is nonempty exactly when the $T$-class of $t$ is fixed by $x$. In that case it is a coset of $C_T(t)$, so the class contributes $|t^T||C_T(t)|=|T|$ to the sum. Every other class contributes zero. The result follows.
\end{proof}

The next two lemmas record the bounds for normal subgroups and the monotonicity properties that will be used below.

\begin{lemma}\label{lem:nagao}
If $N\normal E$, then $k(E)\le k(N)k(E/N)$ and $\kappa(E)\le |N|\kappa(E/N).$
\end{lemma}

\begin{proof}
The first inequality is Nagao's lemma \cite[Lemma~1]{Nagao}. For $U\le E$, apply it to $U\cap N\normal U$.
Since $U/(U\cap N)\cong UN/N\le E/N$, we obtain
\[
 k(U)\le k(U\cap N)k(U/(U\cap N))
 \le |N|\kappa(E/N).
\]
Taking the maximum over $U\le E$ proves the second inequality.
\end{proof}

\begin{lemma}\label{lem:basic-kappa}
Let $E$ be a finite group. If $J\le E$, then $\kappa(J)\le\kappa(E)$. If $\rho:E\to D$ is an epimorphism, then $k(D)\le k(E)$ and $\kappa(D)\le\kappa(E)$.
\end{lemma}

\begin{proof}
The first assertion follows from the definition of $\kappa$. An epimorphism maps conjugacy classes onto conjugacy classes, so $k(D)\le k(E)$. Applying this to $\rho^{-1}(L)\to L$ for each $L\le D$ gives $k(L)\le\kappa(E)$, and hence the last assertion.
\end{proof}

The analogous inequality for ordinary class numbers need not hold for subgroups: $C_8$ is a subgroup of the dihedral group of order $16$, but the former has eight classes and the latter seven.

For an epimorphism $\rho:E\to D$ and a subgroup $J\le D$, write $E_J=\rho^{-1}(J)$. Thus every $E_J$ contains $\ker\rho$. The next lemma will be applied to the inertia groups arising from an action on an abelian normal subgroup.

\begin{lemma}\label{lem:hall}
Let $\rho:E\to D$ be an epimorphism, and let $P\in\Syl_p(D)$. For each $D$-class of $p'$-elements, choose a representative $s$ and a subgroup $S(s)\in\Syl_p(C_D(s))$. Then
\[
 k(E)\le\sum_s k(E_{S(s)})
 \le k_{p'}(D)\kappa(E_P),
\]
where $k_{p'}(D)$ denotes the number of $D$-classes of $p'$-elements. If $D$ is $p$-solvable and $Q\in\Hall_{p'}(D)$, then $k(E)\le k(Q)\kappa(E_P).$

\end{lemma}

\begin{proof}
For each $s$, let $m_s$ count the $E$-classes whose images have $p'$-part conjugate to $s$. These classes partition the classes of $E$, so $k(E)=\sum_s m_s$.

For fixed $s$, let $H=E_{S(s)}$ and choose $x\in E$ with $\rho(x)=s$. Every class counted by $m_s$ has a representative $g$ with $\rho(g)=su$, where $u$ is a $p$-element of $C_D(s)$: simply lift a conjugation taking the $p'$-part to $s$. By Sylow's theorem, a further conjugation in $C_D(s)$ takes $u$ into $S(s)$. Lifting it to $E$ gives a representative in $Hx$. Since $s$ centralizes $S(s)$, the element $x$ normalizes $H$. Lemma~\ref{lem:coset} therefore gives $m_s\le k(H)=k(E_{S(s)})$. Summing proves the first inequality.

Each $S(s)$ is conjugate to a subgroup of $P$. Lifting such a conjugation to $E$ shows that $E_{S(s)}$ is conjugate to a subgroup of $E_P$. Hence $k(E_{S(s)})\le\kappa(E_P)$, which proves the second inequality.

If $D$ is $p$-solvable, Hall's theorem \cite[9.1.6]{RobinsonGroups} shows that every $p'$-element is conjugate into $Q$. Thus $k_{p'}(D)\le k(Q)$, giving the last assertion.
\end{proof}

\begin{lemma}\label{lem:little}
Let $Y$ act on a finite abelian group $A$. Let $\mathcal R_Y$ be a set containing one representative of each $Y$-orbit on $\Irr(A)$. Then
\[
 k(A\rtimes Y)=\sum_{\lambda\in\mathcal R_Y}k(Y_\lambda),
\]
where $Y_\lambda$ is the stabilizer of $\lambda$ in $Y$.
\end{lemma}

\begin{proof}
For $\lambda\in\mathcal R_Y$, the formula $\widetilde\lambda(ay)=\lambda(a)$ for $a\in A$ and $y\in Y_\lambda$ defines a linear character of $A\rtimes Y_\lambda$ extending $\lambda$, since $Y_\lambda$ fixes $\lambda$.
By the Clifford correspondence and Gallagher's theorem \cite[Theorem~6.11 and Corollary~6.17]{Isaacs}, the orbit of $\lambda$ contributes $k(Y_\lambda)$ irreducible characters. Summing over the orbits proves the formula.
\end{proof}

The following comparison for abelian normal subgroups is \cite[Lemma~13.3]{SchmidKGV}. We include a short proof for completeness.

\begin{corollary}\label{cor:abelian-comparison}
Let $W$ be an abelian normal subgroup of $E$, and write $R=E/W$. For the action of $R$ on $W$ induced by conjugation, $k(E)\le k(W\rtimes R).$
\end{corollary}

\begin{proof}
Let $\mathcal R$ contain one representative of each $R$-orbit on $\Irr(W)$. The Clifford--Gallagher formula \cite[p.~18, (1.10b)]{SchmidKGV} and Lemma~\ref{lem:little} give
\[
 k(E)\le\sum_{\lambda\in\mathcal R}k(R_\lambda)
     =k(W\rtimes R).
\]
\end{proof}

The following lemma bounds the contribution of a normal abelian $p$-subgroup.

\begin{lemma}\label{lem:relative}
Let $Y$ act on an abelian $p$-group $A$, and let $\rho:Y\to D=Y/C_Y(A)$ be the quotient map. Suppose that $D$ is $p$-solvable. If $P\in\Syl_p(D)$ and $Y_P=\rho^{-1}(P)$, then
\[
 \kappa(A\rtimes Y)\le |A|\kappa(Y_P).
\]
\end{lemma}

\begin{proof}
Let $U\le A\rtimes Y$, let $W=U\cap A$, and let $R$ be the image of $U$ in $Y$. Then $W$ is $R$-invariant, and $U/W\cong R$ induces on $W$ the action of $R\le Y$. Corollary~\ref{cor:abelian-comparison} gives $k(U)\le k(W\rtimes R)$. Write $D_0=\rho(R)$ and choose $Q\in\Hall_{p'}(D_0)$.

The $R$-orbits on $\Irr(W)$ are the $D_0$-orbits. In each orbit choose a character $\mu$. Hall's theorem \cite[9.1.6]{RobinsonGroups}, applied in $(D_0)_\mu$ and $D_0$, gives $H\in\Hall_{p'}((D_0)_\mu)$ and $d\in D_0$ such that $dHd^{-1}\le Q$.
Let $\lambda=d\cdot\mu$. Since $(D_0)_\lambda=d(D_0)_\mu d^{-1}$, the subgroup $dHd^{-1}$ is a Hall $p'$-subgroup of $(D_0)_\lambda$. The $p'$-subgroup $Q_\lambda=Q\cap(D_0)_\lambda$ contains $dHd^{-1}$, so $Q_\lambda=dHd^{-1}$. We may therefore choose a set $\mathcal R$ of representatives for the $D_0$-orbits on $\Irr(W)$ such that $Q_\lambda$ is a Hall $p'$-subgroup of $(D_0)_\lambda$ for every $\lambda\in\mathcal R$.

For $\lambda\in\mathcal R$, the map $R_\lambda\to (D_0)_\lambda$ induced by $\rho$ is onto. Choose $S\in\Syl_p((D_0)_\lambda)$. Its inverse image in $R_\lambda$ is contained in a $Y$-conjugate of $Y_P$, since $S$ is contained in a $D$-conjugate of $P$. Lemmas~\ref{lem:hall} and~\ref{lem:basic-kappa} therefore give $k(R_\lambda)\le k(Q_\lambda)\kappa(Y_P)$. Distinct members of $\mathcal R$ lie in distinct $Q$-orbits. Summing over $\mathcal R$ and using Lemma~\ref{lem:little} for both actions yields
\[
 k(W\rtimes R)=\sum_{\lambda\in\mathcal R}k(R_\lambda)
 \le \kappa(Y_P)\sum_{\lambda\in\mathcal R}k(Q_\lambda)
 \le \kappa(Y_P)k(W\rtimes Q).
\]

Since $Q$ acts faithfully on $A$, we have $C_{A\rtimes Q}(A)=A$. The normal $p'$-subgroup $O_{p'}(A\rtimes Q)$ centralizes $A$ and hence is trivial. The group $A\rtimes Q$ is $p$-solvable and $W\rtimes Q$ is one of its subgroups. Thus \cite[Theorem~8]{SambaleKB}, with $\pi=\{p\}$, gives $k(W\rtimes Q)\le |A\rtimes Q|_p=|A|$. Combining the inequalities and taking the maximum over $U$ proves the lemma.
\end{proof}

\section{Proof of Theorem~\ref{thm:abelian-normal}}\label{sec:abelian-normal}

For a group $H$ acting on a finite abelian group $V$, write
\[
 b(V,H)=|V|\prod_{q\in\pi(V)}|C_H(V_{q'})|_q.
\]

\begin{proposition}\label{prop:semidirect}
Let a finite group $H$ act faithfully on a finite abelian group $V$. If $H$ is $q$-solvable for every $q\in\pi(V)$, then $\kappa(V\rtimes H)\le b(V,H)$.
\end{proposition}

\begin{proof}
We argue by induction on $|\pi(V)|$. If $V=1$, then $H=1$ by faithfulness. Otherwise choose $p\in\pi(V)$ and write $A=V_p$, $B=V_{p'}$, $L=C_H(A)$, and $K=C_H(B)$. Thus $L\cap K=1$. Let $P\in\Syl_p(H/L)$ and let $T$ be its inverse image in $H$. The action of $B\rtimes H$ on $A$ has kernel $B\rtimes L$, and the inverse image of $P$ in $B\rtimes H$ is $B\rtimes T$. Applying Lemma~\ref{lem:relative} to this action gives
\[
 \kappa(V\rtimes H)\le |A|\kappa(B\rtimes T).
\]

Let $S=T\cap K$. The isomorphism $K\to KL/L$ sends $S$ onto $P\cap(KL/L)$. Since $KL/L$ is normal in $H/L$, we have $S\in\Syl_p(K)$. Also $S=C_T(B)$, so $S$ is normal in $B\rtimes T$ and $T/S$ acts faithfully on $B$. The group $T/S$ is $q$-solvable for every $q\in\pi(B)$. Lemma~\ref{lem:nagao} and the induction hypothesis give
\[
 \kappa(B\rtimes T)\le |S|\kappa(B\rtimes(T/S))\le |K|_p b(B,T/S).
\]

For each $q\in\pi(B)$ we have $V_{q'}=A\times B_{q'}$ and $L\le T$, so $C_T(B_{q'})\cap L=C_H(V_{q'})$. Hence $C_T(B_{q'})/C_H(V_{q'})$ embeds in the $p$-group $T/L$. Since $S$ is also a $p$-group and $q\ne p$, it follows that
\[
 |C_{T/S}(B_{q'})|_q=|C_T(B_{q'})/S|_q=|C_H(V_{q'})|_q.
\]
Together with $K=C_H(V_{p'})$, this gives
$\kappa(V\rtimes H)\le |A|\,|K|_p\,b(B,T/S)=b(V,H)$, as required.
\end{proof}

\begin{proof}[Proof of Theorem~\ref{thm:abelian-normal}]
Since $C_G(A)=A$, the quotient $H=G/A$ acts faithfully on $A$. For $U\le G$, let $W=U\cap A$ and $R=UA/A\le H$. Then $U/W\cong R$ and $W\rtimes R\le A\rtimes H$. Since $H$ is $p$-solvable for each $p\mid |A|$, Corollary~\ref{cor:abelian-comparison} and Proposition~\ref{prop:semidirect} give
\[
 k(U)\le k(W\rtimes R)\le\kappa(A\rtimes H)\le b(A,H).
\]
For each $p\mid |A|$, we have $C_G(A_{p'})/A=C_H(A_{p'})$. Therefore
$b(A,H)=\prod_{p\mid |A|}|C_G(A_{p'})|_p$. Taking the maximum over $U$ proves the theorem.
\end{proof}

\section{Proof of Theorem~\ref{thm:main}}\label{sec:injector-proof}

We first recall Mann's description of nilpotent injectors \cite{Mann}; see also \cite[Section~2 and Remark~1]{ALS}.

\begin{proposition}\label{prop:injector}
Let $G$ be $\mathcal N$-constrained, and write $F=\F(G)$. The nilpotent injectors of $G$ are the maximal nilpotent subgroups containing $F$. For each $p\mid |F|$, choose $S_p\in\Syl_p(C_G(F_{p'})).$ The subgroups $S_p$ commute for distinct primes, their product is a nilpotent injector, and every nilpotent injector is obtained in this way. In particular,
\[
 \iota(G)=\prod_{p\mid |F|}|C_G(F_{p'})|_p.
\]
If a nilpotent injector $I$ of $G$ is contained in $J\le G$, then $I$ is a nilpotent injector of $J$.
\end{proposition}

The construction follows from Mann's proof of Theorem~1, and the last assertion follows from his Theorem~2(e), whose containment hypothesis holds because $F\le I\le J$. The order formula
follows by taking the product of the Sylow subgroup orders.

The next proposition shows that one may replace $F$ by any self-centralizing abelian normal subgroup $A$ in Mann's construction. The centralizers $C_G(A_{p'})$ in Theorem~\ref{thm:abelian-normal} thus determine the nilpotent injectors of $G$.

\begin{proposition}\label{prop:abelian-injectors}
Let $A$ be an abelian normal subgroup of a finite group $G$, and suppose that $C_G(A)=A$. Write $F=\F(G)$. Then $G$ is $\mathcal N$-constrained and $\pi(F)=\pi(A)$. For each $p\in\pi(A)$, the groups $C_G(A_{p'})$ and $C_G(F_{p'})$ have the same $p$-subgroups. Choose $S_p\in\Syl_p(C_G(A_{p'}))$ for each such $p$. The subgroups $S_p$ commute for distinct primes, their product is a nilpotent injector of $G$, and every nilpotent injector is obtained in this way. In particular,
\[
 \iota(G)=\prod_{p\in\pi(A)}|C_G(A_{p'})|_p.
\]
\end{proposition}

\begin{proof}
Since $A$ is abelian and normal, $A\le F$. Hence $C_G(F)\le C_G(A)=A\le F$, so $G$ is $\mathcal N$-constrained. If $q\notin\pi(A)$, then $A\le F_{q'}$ and $F_q$ centralizes $A$. Thus $F_q\le C_G(A)=A$, forcing $F_q=1$. This proves $\pi(F)=\pi(A)$.

Fix $p\in\pi(A)$. Since $F_{p'}$ centralizes $A_p$, we have $F_{p'}\cap C_G(A_{p'})=F_{p'}\cap C_G(A)=A_{p'}.$ Let $x$ be a $p$-element of $C_G(A_{p'})$ and let $y\in F_{p'}$. Since $A_{p'}$ is normal in $G$, its centralizer $C_G(A_{p'})$ is normal in $G$ and contains both $x$ and $x^y$. Thus $a=x^{-1}x^y$ belongs to $C_G(A_{p'})$. Also $F_{p'}$ is normal in $G$, so $y^x\in F_{p'}$ and $a=(y^x)^{-1}y\in F_{p'}$. Hence $a\in F_{p'}\cap C_G(A_{p'})=A_{p'}$. Since $x$ centralizes $a$ and their orders are coprime, $|x^y|=|xa|=|x||a|$. But $|x^y|=|x|$, so $a=1$. Thus $x$ centralizes $F_{p'}$.

As $A_{p'}\le F_{p'}$, we also have $C_G(F_{p'})\le C_G(A_{p'})$. The two centralizers therefore have the same $p$-subgroups. Proposition~\ref{prop:injector} now gives the description of the nilpotent injectors and the formula for $\iota(G)$.
\end{proof}

Thus the right-hand side of Theorem~\ref{thm:abelian-normal} is $\iota(G)$ and does not depend on the choice of $A$. In particular, if $H$ acts faithfully on a finite abelian group $V$, then $C_{V\rtimes H}(V)=V$ and
\[
 b(V,H)=\iota(V\rtimes H).
\]

Theorem~\ref{thm:abelian-normal} and Proposition~\ref{prop:abelian-injectors} together give Theorem~\ref{thm:main} when $G$ has a self-centralizing abelian normal subgroup. The next lemma reduces the general case to this one by passing to $G/\Phi(\F(G))$.

\begin{lemma}\label{lem:frattini}
Let $G$ be $\mathcal N$-constrained, and write $F=\F(G)$ and $N=\Phi(F)$. Then $G/N$ is $\mathcal N$-constrained, and $\iota(G)=|N|\iota(G/N).$
\end{lemma}

\begin{proof}
By \cite[5.2.13(ii), 5.2.15(i), and 5.3.2]{RobinsonGroups}, we have $\F(G/N)=F/N$, and $F/N$ is abelian.

Let $D$ be the full inverse image of $C_{G/N}(F/N)$ in $G$. Then $D\normal G$, $F\le D$, and $[D,F]\le N$.
For each $q\in\pi(F)$, let $\rho_q:\Aut(F_q)\longrightarrow\Aut(F_q/\Phi(F_q))$ be the natural homomorphism. Since $[D,F_q]\le N\cap F_q=\Phi(F_q)$, the group $D$ acts trivially on $F_q/\Phi(F_q)$. Conjugation therefore gives an embedding
\[
 D/C_G(F)\longrightarrow
 \prod_{q\in\pi(F)}\ker\rho_q.
\]
Each factor on the right is a $q$-group by P.~Hall's theorem \cite[5.3.3]{RobinsonGroups}, so $D/C_G(F)$ is nilpotent. Since $C_G(F)\le F\le D$, the quotient $D/F$ is nilpotent. Also, $F/N\le Z(D/N)$, so $D/N$ is nilpotent. As $F\normal D$, we have $N=\Phi(F)\le\Phi(D)$ by \cite[5.2.13(ii)]{RobinsonGroups}. Thus $D/\Phi(D)$ is nilpotent, and hence $D$ is nilpotent by \cite[5.2.15(i)]{RobinsonGroups}. Now $D\normal G$ gives $D\le F$, so $D=F$. Consequently, $C_{G/N}(F/N)=F/N$, and $G/N$ is $\mathcal N$-constrained.

Let $I$ be a nilpotent injector of $G$. Then $N\le F\le I$, and $I/N$ is nilpotent and contains $\F(G/N)=F/N$.
Suppose that $I/N\le J/N\le G/N$ and that $J/N$ is nilpotent. Since $F\normal J$, we have $N=\Phi(F)\le\Phi(J)$. Thus $J/\Phi(J)$ is nilpotent, and hence $J$ is nilpotent. The maximality of $I$ gives $J=I$. By Proposition~\ref{prop:injector}, $I/N$ is a nilpotent injector of $G/N$. Taking orders gives the asserted formula for $\iota(G)$.
\end{proof}

\begin{proof}[Proof of Theorem~\ref{thm:main}]
Write $F=\F(G)$, $N=\Phi(F)$, and $\overline G=G/N$. By Lemma~\ref{lem:frattini} and its proof, $\overline G$ is $\mathcal N$-constrained, and $V=F/N=\F(\overline G)$ is abelian with $C_{\overline G}(V)=V$.
Since $\pi(V)\subseteq\pi(F)$, the group $\overline G$ is $q$-solvable for every $q\in\pi(V)$. Applying Theorem~\ref{thm:abelian-normal} and Proposition~\ref{prop:abelian-injectors} to $V\normal\overline G$, we obtain
\[
 \kappa(\overline G)\le
 \prod_{q\in\pi(V)}|C_{\overline G}(V_{q'})|_q
 =\iota(\overline G).
\]
Lemmas~\ref{lem:nagao} and~\ref{lem:frattini} now yield $\kappa(G)\le |N|\kappa(\overline G) \le |N|\iota(\overline G)=\iota(G).$ For solvable $G$, the condition $C_G(F)\le F$ is the standard self-centralizing property of the Fitting subgroup \cite[5.4.4(ii)]{RobinsonGroups}.
\end{proof}

The following example compares the bound in Theorem~\ref{thm:main} with $|G|_{\pi(\F(G))}$.

\begin{example}\label{ex:strict-injector-bound}
Let $V=V_4\times C_3$, where $V_4$ is the Klein four group. Let $H=S_3$ act on $V_4$ by permuting its three nonidentity elements, and on $C_3$ through $H/A_3\cong C_2$ by inversion. Set $G=V\rtimes H$.
The four $H$-orbits on $\Irr(V)$ are determined by which coordinates are nonprincipal. Their stabilizers are isomorphic to $S_3,C_2,C_3,1$, so Lemma~\ref{lem:little} gives $k(G)=3+2+3+1=9$.

The action on $V_4$ is faithful, so $C_G(V_4)=C_G(V)=V$, while $C_G(C_3)=V\rtimes A_3$.
Proposition~\ref{prop:abelian-injectors} gives $\pi(\F(G))=\{2,3\}$ and $\iota(G)=|V\rtimes A_3|_2\,|V|_3=12$.
Since $k(V)=12$, Theorem~\ref{thm:main} yields
\[
 k(G)=9<\kappa(G)=\iota(G)=12<|G|_{\pi(\F(G))}=72.
\]
Applying the same argument to $V^m\normal G^m$ gives $\kappa(G^m)=\iota(G^m)=12^m$ and $|G^m|_{\pi(\F(G^m))}=72^m$ for every $m\ge1$.
\end{example}

\section{Proof of Theorem~\ref{thm:piblock}}\label{sec:piblocks}

We apply Theorem~\ref{thm:main} to $\pi$-blocks. We use Slattery's theory \cite{SlatteryI,SlatteryII}, with the notation and defect groups described in \cite[Definition~2.1]{SambaleLandau}. A $\pi$-block of a $\pi$-separable group $G$ is a minimal nonempty subset of $\Irr(G)$ which is a union of $p$-blocks for every
$p\in\pi$. For such a block $B$, we write $k(B)=|B|$. Sambale proved that $k(B)\le |D|$, where $D$ is a defect group of $B$ \cite[Theorem~3]{SambaleKB}. To obtain the bound in Theorem~\ref{thm:piblock}, we first relate nilpotent injectors to Hall subgroups.

\begin{lemma}\label{lem:app-pi-constrained}
Let $Q$ be $\pi$-solvable with $O_{\pi'}(Q)=1$. Then $F=\F(Q)$ is a $\pi$-group and $C_Q(F)\le F$.
\end{lemma}

\begin{proof}
Every Sylow subgroup of $F$ is normal in $Q$, so $O_{\pi'}(Q)=1$ implies that $F$ is a $\pi$-group. Let $S$ be the largest solvable normal subgroup of $Q$. Since $Q$ is $\pi$-solvable, $O_\pi(Q)$ is solvable and hence $O_\pi(Q)\le S$. The Hall--Higman theorem \cite[9.3.1]{RobinsonGroups} gives
\[
 C_Q(S)\le C_Q(O_\pi(Q))\le O_\pi(Q)\le S.
\]
Mann's criterion \cite[Proposition~1]{Mann} now gives $C_Q(F)\le F$.
\end{proof}

\begin{lemma}\label{lem:app-hall-injector}
Let $Q$ be $\mathcal N$-constrained, suppose that $\F(Q)$ is a $\pi$-group, and let $D_0$ be a Hall $\pi$-subgroup of $Q$. Then $D_0$ is $\mathcal N$-constrained and $\iota(Q)=\iota(D_0)$.
\end{lemma}

\begin{proof}
Write $F=\F(Q)$. Since $F$ is a normal $\pi$-subgroup, $F\le D_0$. Thus $C_{D_0}(\F(D_0))\le C_Q(F)\le F\le\F(D_0)$, so $D_0$ is $\mathcal N$-constrained.
For each $p\mid |F|$, the subgroup $C_Q(F_{p'})$ is normal in $Q$. Its intersection with $D_0$ is therefore a Hall $\pi$-subgroup of $C_Q(F_{p'})$ and contains a Sylow $p$-subgroup $S_p$ of that centralizer.
By Proposition~\ref{prop:injector}, the product $I=\prod_{p\mid |F|}S_p$ is a nilpotent injector of $Q$. Since $I\le D_0$, the last assertion of the same proposition makes $I$ a nilpotent injector of $D_0$. Hence $\iota(Q)=|I|=\iota(D_0)$.
\end{proof}

The following bound is a standard consequence of Clifford--Gallagher theory \cite[Lemma~2]{SchmidExtensions}; it is also used in \cite[proof of Theorem~3]{SambaleKB}. For $N\normal T$ and $\lambda\in\Irr(N)$, write $\Irr(T\mid\lambda)$ for the irreducible characters of $T$ whose restrictions to $N$ contain $\lambda$.

\begin{lemma}\label{lem:app-invariant-count}
Let $N\normal T$ and let $\lambda\in\Irr(N)$ be $T$-invariant. Then $|\Irr(T\mid\lambda)|\le k(T/N).$
\end{lemma}

\begin{proof}[Proof of Theorem~\ref{thm:piblock}]
We follow the idea of Sambale's proof of \cite[Theorem~3]{SambaleKB}. Let $N=O_{\pi'}(G)$ and choose $\lambda\in\Irr(N)$ lying under $B$. The Fong--Reynolds correspondence \cite[Theorem~2.3]{SambaleLandau} replaces $B$ by a block of $G_\lambda$ with the same number of
characters and the same defect groups, up to conjugacy. Hence, by induction on $|G|$, we may assume that $\lambda$ is $G$-stable and $B=\Irr(G\mid\lambda)$ \cite[Theorem~2.8]{SlatteryI}.
By the definition of defect groups \cite[Definition~2.1]{SambaleLandau}, $D$ is a Hall $\pi$-subgroup of $G$.

Since $G$ is $\pi$-separable, its composition factors of $\pi$-order are sections of the solvable Hall $\pi$-subgroup $D$ and hence are solvable. Thus $G$ is $\pi$-solvable. Set $Q=G/N$ and $D_0=DN/N$. Then $D_0\cong D$ is a Hall $\pi$-subgroup of $Q$. Note that $O_{\pi'}(Q)=1$. By Lemma~\ref{lem:app-pi-constrained}, $Q$ is $\mathcal N$-constrained and $\pi(\F(Q))\subseteq\pi$. Theorem~\ref{thm:main} therefore applies to $Q$. Together with Lemmas~\ref{lem:app-invariant-count} and
\ref{lem:app-hall-injector}, it gives
\[
 k(B)=|\Irr(G\mid\lambda)|
 \le k(Q)\le\iota(Q)=\iota(D_0)=\iota(D).\qedhere
\]
\end{proof}

If $\pi=\{p\}$, then $D$ is a $p$-group and $\iota(D)=|D|$. If $G$ is solvable and $\pi=\pi(G)$, then $\Irr(G)$ is its unique $\pi$-block, with defect group $G$, and Theorem~\ref{thm:piblock} gives Thompson's bound. For a nonnilpotent solvable defect group, $\iota(D)<|D|$.

We finish with two examples. The first shows that $k(B)=\iota(D)$ can hold with $G$ nonsolvable and $|D|/\iota(D)$ arbitrarily large.

\begin{example}\label{ex:app-nonsolvable-block}
Let $\pi=\{2,3,5\}$ and let $G=V\rtimes A_5$, where $V=\mathbb F_7^5$ and $A_5$ permutes the coordinates. Then $G$ is $\pi$-separable and nonsolvable. For a primitive seventh root of unity $\zeta$, define
\[
 \lambda(x_1,\ldots,x_5)=\zeta^{x_1}.
\]
Then $\lambda$ is a linear character of $V$. Its $A_5$-conjugates are the five distinct characters $\lambda_i(x_1,\ldots,x_5)=\zeta^{x_i},$ where $1\le i\le5$, obtained by permuting the coordinates.
A permutation fixes $\lambda$ if and only if it fixes the first coordinate, so the inertia group of $\lambda$ is $T=V\rtimes A_4$. We have $O_{\pi'}(G)=O_{\pi'}(T)=V$, and $\lambda$ extends to $T$ by
$\widetilde\lambda(v,a)=\lambda(v)$. By \cite[Proposition~2.2(v)]{SambaleLandau}, $b=\Irr(T\mid\lambda)$ is a $\pi$-block. It follows from Gallagher's theorem \cite[Corollary~6.17]{Isaacs} that $b=\{\widetilde\lambda\psi:\psi\in\Irr(T/V)\}.$ Note that $T/V\cong A_4$. Then $k(b)=4$, and  $D=A_4$ is a defect group of $b$. The Fong--Reynolds correspondent of $b$ in $G$ is
\[
 B=\{(\widetilde\lambda\psi)^G:\psi\in\Irr(T/V)\}.
\]
It has the same defect group and character degrees $5,5,5,15$. Since the nilpotent injector of $D=A_4$ is $C_2^2,$ we have that $k(B)=4=\iota(D)<|D|=12.$  Applying the same construction to $G^m$ and the product character $\lambda^{\otimes m}$ gives blocks $B_m$ with defect groups $D_m=A_4^m$ and $k(B_m)=4^m=\iota(D_m).$ In particular, $|D_m|/\iota(D_m)=3^m$ is unbounded.
\end{example}

The second example shows that $\iota(D)$ cannot be replaced by $k(D)$.

\begin{example}\label{ex:app-not-class-number-defect}
Let $P=C_{29}$, $X=P\rtimes\Aut(P)$, and $\pi=\{7,29\}$. The group $X$ is a Frobenius group with kernel $P$, so $O_{\pi'}(X)=1$. By \cite[Definition~2.1 and Proposition~2.2(v)]{SambaleLandau}, $B=\Irr(X)$ is the unique $\pi$-block and its defect groups are the Hall $\pi$-subgroups of $X$. We take $D=P\rtimes C_7$, where $C_7\le\Aut(P)\cong C_{28}$. The Frobenius kernel $P$ is the unique nilpotent injector of $D$. Hence
\[
 k(D)=11<k(B)=29=\iota(D)<|D|=203.
\]
\end{example}

\section{Coprime automorphisms}\label{sec:coprime-automorphisms}

Let $E=G\rtimes A$, where $A\le\Aut(G)$ and $(|G|,|A|)=1$. Sambale proved that $k(E)\le |G|$ \cite[Theorem~1]{SambaleKB}.
For a $\pi$-separable group $X$ with $O_{\pi'}(X)=1$, Sambale also proved that $k(U)\le |X|_\pi$ for every $U\le X$ \cite[Theorem~8]{SambaleKB}.

To apply this result to $E$, take $\pi=\pi(G)$. Then $G$ is a normal Hall $\pi$-subgroup of $E$, so $E$ is $\pi$-separable and $|E|_\pi=|G|$.
If $ga\in C_E(G)$ with $g\in G$ and $a\in A$, then $a$ acts on $G$ as conjugation by $g^{-1}$. Since $A\cap\operatorname{Inn}(G)=1$ by coprimeness, $C_E(G)=Z(G)$.
The normal subgroups $O_{\pi'}(E)$ and $G$ have coprime orders and hence centralize each other. Thus $O_{\pi'}(E)\le Z(G)\le G$, so $O_{\pi'}(E)=1$.
Sambale's bound now gives $\kappa(E)\le |G|$. When $G$ satisfies the hypotheses of Theorem~\ref{thm:main}, the following corollary replaces $|G|$ by $\iota(G)$.

\begin{corollary}\label{cor:coprime-injector}
Let $G$ be $\mathcal N$-constrained and $p$-solvable for every $p\mid |\F(G)|$. If $A\le\Aut(G)$ and $(|G|,|A|)=1$, then $\kappa(G\rtimes A)\le\iota(G).$ In particular, this conclusion holds whenever $G$ is solvable.
\end{corollary}

\begin{proof}
Let $E=G\rtimes A$, $F=\F(G)$, and $\sigma=\pi(F)$. Since $G$ is $\sigma$-solvable and $E/G$ is a $\sigma'$-group, $E$ is $\sigma$-solvable.
The normal subgroup $O_{\sigma'}(G)$ centralizes $F$ by coprimeness, so $C_G(F)\le F$ gives $O_{\sigma'}(G)=1$.
Hence $R=O_{\sigma'}(E)$ has trivial intersection with $G$. Since $R$ and $G$ are normal in $E$, they commute. Thus $R\le C_E(G)=Z(G)\le G$, and $R=1$.

Lemma~\ref{lem:app-pi-constrained} now shows that $E$ is $\mathcal N$-constrained and $\F(E)$ is a $\sigma$-group. Since $\sigma\subseteq\pi(G)$ and $G$ is a Hall $\pi(G)$-subgroup of $E$, Lemma~\ref{lem:app-hall-injector} gives $\iota(E)=\iota(G)$. Theorem~\ref{thm:main} therefore yields $\kappa(E)\le\iota(G)$.
\end{proof}

If $G$ has an abelian nilpotent injector $I$, then $k(I)=|I|=\iota(G)$, so equality holds in Corollary~\ref{cor:coprime-injector}.

\begin{corollary}\label{cor:coprime-equality}
Under the hypotheses of Corollary~\ref{cor:coprime-injector}, suppose that $G$ has an abelian nilpotent injector $I$. Then
\[
 \kappa(G\rtimes A)=\kappa(G)=|I|.
\]
\end{corollary}

\begin{proof}
Since $I\le G\le G\rtimes A$ and $I$ is abelian, we have
\[
 |I|=k(I)\le\kappa(G)\le\kappa(G\rtimes A)\le\iota(G)=|I|,
\]
where the last inequality is Corollary~\ref{cor:coprime-injector}.
\end{proof}

We compare this equality case with Sambale's bound for coprime actions of $A_5$.

\begin{example}\label{ex:coprime-sharp}
Let $D=P\rtimes C_7$ with $P=C_{29}$ as in Example~\ref{ex:app-not-class-number-defect}, and let $Z\cong C_7$. For $m\ge1$, set $G_m=(D^m)^5\times Z$.
Let $A_5$ permute the five copies of $D^m$ and fix $Z$ pointwise, and write $E_m=G_m\rtimes A_5$. This action is faithful and coprime.

Write $I_m=P^{5m}\times Z$. Since $C_D(P)=P$, we have $C_{G_m}(P^{5m})=I_m$, and $Z$ is central in $G_m$.
Thus $I_m$ is a self-centralizing abelian normal subgroup. In Proposition~\ref{prop:abelian-injectors}, the corresponding Sylow subgroups are $Z$ and $P^{5m}$, so $I_m$ is a nilpotent injector of $G_m$.
Corollary~\ref{cor:coprime-equality} gives $\kappa(E_m)=\iota(G_m)=7\cdot29^{5m}$.

Both $Z$ and $P^{5m}$ are normal in $E_m$, so $O_{\pi'}(E_m)=1$ requires $7,29\in\pi$.
The choice $\pi=\pi(G_m)=\{7,29\}$ satisfies the hypotheses of \cite[Theorem~8]{SambaleKB} by the argument at the start of this section.
The smallest upper bound that theorem gives for $E_m$ is therefore $|E_m|_{\{7,29\}}=|G_m|=7\cdot203^{5m}$, which is $7^{5m}$ times $\iota(G_m)$.
\end{example}

\begin{remark}\label{rem:coprime-hypothesis}
The coprimeness assumption in Corollary~\ref{cor:coprime-injector} cannot be replaced by $(|A|,|\F(G)|)=1$. Indeed, let $G=S_3$, choose a transposition $t\in G$, and let $A\cong C_2$ be generated by the inner automorphism induced by $t$. Then $\F(G)=A_3$, so $(|A|,|\F(G)|)=1$ and $\iota(G)=3$. If $a$ denotes the nonidentity element of the complement $A$ in $E=G\rtimes A$, then $ta$ is a central involution outside $G$. Consequently, $E=G\times\langle ta\rangle\cong S_3\times C_2$ and  $k(E)=6>\iota(G).$
\end{remark}

\section*{Origin of this work and a further question}

This work began with Isaacs's correspondence for Carter subgroups \cite[Theorem~A and Corollary~B]{IsaacsCarter} and the duality between Carter subgroups and nilpotent injectors
\cite[p.~283]{RobinsonGroups}. Computations suggested $k(G)\le |I|$ for a nilpotent injector $I$. The author later learned from Robinson \cite[p.~350]{Robinson} that Thompson had posed the same question. This encouraged the author to seek a proof.
After several unsuccessful independent attempts, the author revisited the problem with the aid of more capable AI tools and developed a proof for finite solvable groups.
The author then proposed extending the argument. With continued AI assistance, the author established the more general bound in Theorem~\ref{thm:main} and its applications to $\pi$-blocks and coprime automorphisms.

Isaacs's correspondence also motivates a further question. Let $G$ be a finite solvable group and let $I$ be a nilpotent injector of $G$. Theorem~\ref{thm:main} gives the numerical inequality $|\Irr(G)|\le |I|$. Can one construct an injection $\Irr(G)\hookrightarrow I$ directly from character theory, thereby proving this bound constructively?

\section*{Declaration of AI use}

OpenAI's ChatGPT-6 Astra provided substantial assistance with the initial proof of Thompson's inequality.
The author also used ChatGPT and Codex in developing the subsequent arguments and preparing the manuscript.
The author revised and independently verified the proofs and takes full responsibility for the paper.

\begingroup
\setstretch{1.0}

\endgroup
\end{document}